\documentclass[11pt]{article}
\usepackage{amsmath,amssymb,amsthm}
\usepackage[hidelinks]{hyperref}

\newtheorem{theorem}{Theorem}
\newtheorem{lemma}[theorem]{Lemma}
\newtheorem{proposition}[theorem]{Proposition}

\newtheorem{definition}[theorem]{Definition}
\newtheorem{remark}[theorem]{Remark}

\newcommand{\Gal}{\operatorname{Gal}}
\newcommand{\Aut}{\operatorname{Aut}}
\newcommand{\Inn}{\operatorname{Inn}}
\newcommand{\Ksep}{K_{\mathrm{sep}}}

\DeclareMathOperator{\disc}{disc}

\title{On two problems concerning GAR-realizations of alternating groups}

\author{Sela Fried\\
  \small Department of Computer Science, Israel Academic College\\
  \small Ramat Gan, Israel\\
  \small\texttt{friedsela@gmail.com}}
\date{}

\begin{document}

\maketitle

\begin{abstract}
In Problems~36.2.6 and~36.2.7 of \emph{Field Arithmetic},
Fried and Jarden ask whether $A_6$ is GAR over $\mathbb Q$
and whether $A_n$ is GAR over every field of
characteristic~$2$ for $n\notin\{3,6\}$, respectively.
We answer the first question in the negative and the
second in the affirmative. Moreover, we prove that
$A_6$ is GAR over every field of characteristic~$2$.
Thus, $A_n$ is GAR over every field of characteristic~$2$
for every $n\ne3$.
\end{abstract}

\section{Introduction}

GAR-realizations arise in the study of finite Galois embedding
problems. By Matzat's embedding theorem
\cite[Chapter~IV, Theorem~3.2]{MalleMatzat}, if a finite group $G$
is GAR over a Hilbertian field $K$, then every finite embedding
problem over $K$ with kernel $G$ has a proper solution. For the
alternating groups, Brink \cite[Theorem~15]{Brink} proved that $A_n$
is GAR over every field of characteristic different from $2$ whenever
$n\geq4$ and $n\ne6$. In characteristic~$2$, Abhyankar and Yie
\cite{AbhyankarYie} constructed unramified coverings of
the affine line with Galois groups $A_6$ and $A_7$.
The GAR problem, however, involves additional
automorphism and rationality conditions. In particular,
a one-parameter GAR-realization of $A_6$ over
$\mathbb F_2$ would induce an embedding
\[
 \Aut(A_6)/\Inn(A_6)
 \hookrightarrow
 \Aut_{\mathbb F_2}(\mathbb F_2(t))
 \cong\operatorname{PGL}_2(\mathbb F_2)\cong S_3.
\]
This is impossible, since
$\Aut(A_6)/\Inn(A_6)\cong C_2\times C_2$
\cite[p.~4]{Atlas}.

In this work we settle two questions of Fried and Jarden
\cite[Problems~36.2.6 and~36.2.7]{FJ}. First, using the Mathieu group $M_{10}$ we show that $A_6$ is not GAR over $\mathbb{Q}$. Second, we prove that $A_n$ is GAR
over every field of characteristic $2$ for every 
$n\neq 3$. This is done by constructing explicit polynomials
with Galois group $\Aut(A_n)$ for $n\geq4$ and
determining the corresponding fixed fields of $A_n$.

We begin by introducing some notation. Let $\mathbb{N}$ denote the set of natural numbers $\{1,2,\ldots\}$. For a field $K$, we denote by $\tilde K$ and $K_{\mathrm{sep}}$ an algebraic closure and a separable closure of $K$, respectively.
For a separable polynomial $f\in K[X]$ with splitting field $L$ over $K$,
we write $\operatorname{Gal}(f,K)$ for $\operatorname{Gal}(L/K)$,
viewed as a permutation group on the roots of $f$. If a group $G$ acts on a field $F$ by automorphisms, we denote its
fixed field by
\[
F^G=\{x\in F:\sigma(x)=x\text{ for every }\sigma\in G\}.
\]
For a field extension $F/K$, we let $\operatorname{trans.deg}(F/K)$ denote the transcendence degree of $F/K$. For $n\in\mathbb N$, let $S_n$ and $A_n$ denote the symmetric and alternating group on $n$ letters, respectively. We denote by $C_m$ the cyclic group of order $m$
and by $\mathbb F_2$ the field with two elements. We use boldface to denote tuples of elements. For example, we write $\boldsymbol{t}=(t_1,\ldots,t_r)$ and
$K(\boldsymbol{t})=K(t_1,\ldots,t_r)$. For a separable polynomial $f(X)$ over a field of characteristic $2$,
with roots $x_1,\ldots,x_n$, we denote by $\operatorname{Berl}(f)$
its Berlekamp discriminant \cite{Berlekamp}, defined by
\[
\operatorname{Berl}(f)=\sum_{1\le i<j\le n}
\frac{x_i x_j}{(x_i+x_j)^2}.
\]
We recall the definition of a GAR group (e.g., \cite[Definition~18.8.1]{FJ}).

\begin{definition}\label{d1}
A finite group $G$ with trivial center is said to be \textnormal{GAR} over $K$
if there is a tuple $\boldsymbol{t}$ of algebraically independent
elements over $K$ such that the following conditions hold:
\begin{itemize}
\item[(a)]
There exists a finite extension $F$ of $K(\boldsymbol{t})$, regular over $K$,
on which $\operatorname{Aut}(G)$ acts as a group of $K$-automorphisms, such that
$F^G=K(\boldsymbol{t})$, where we identify $G$ with
$\operatorname{Inn}(G)$ via conjugation.
\item[(b)] Every extension $E'$ of $F^{\operatorname{Aut}(G)}$ satisfying
$E'K_{\mathrm{sep}}
=K_{\mathrm{sep}}(\boldsymbol{t})$
is purely transcendental over
$E'\cap K_{\mathrm{sep}}$.
\end{itemize}
\end{definition}

The following theorem resolves Problem~36.2.6 in
\cite{FJ} in the negative. Since its proof is short,
we settle this problem first and then turn to the
more involved case of characteristic~$2$.

\begin{theorem}
The alternating group $A_6$ is not \textnormal{GAR}
over $\mathbb{Q}$.
\end{theorem}

\begin{proof}
By \cite[p.~xxiv]{Atlas}, the Mathieu group $M_{10}$ admits a
nonsplit exact sequence
\[
1\longrightarrow A_{6}\longrightarrow M_{10}\overset{\pi}{\longrightarrow}C_{2}\longrightarrow1.
\]
Thus, every involution of $M_{10}$ lies in $A_6$. Indeed, an involution
outside $A_6$ would give a section of $\pi$ by lifting the generator
of $C_2$. Identify $C_2$ with $\Gal(\mathbb Q(i)/\mathbb Q)$ and let $\rho:\Gal(\tilde{\mathbb Q}/\mathbb Q)\to \Gal(\mathbb Q(i)/\mathbb Q)$
be the restriction map.
Suppose that $A_6$ is GAR over $\mathbb Q$. Since $\mathbb Q$ is
Hilbertian and $\ker\pi\cong A_6$, Matzat's embedding theorem
\cite[Chapter~IV, Theorem~3.2]{MalleMatzat} gives a proper solution
of the embedding problem $(\rho,\pi)$. In particular, there is a
homomorphism
$\psi:\Gal(\tilde{\mathbb Q}/\mathbb Q)\longrightarrow M_{10}$ with $\pi\circ\psi=\rho$.
Let $c$ be complex conjugation. Since $c(i)=-i$, we have
$\pi(\psi(c))=\rho(c)\ne 1$. Thus, $\psi(c)\notin A_6$.
But $c^2=1$ and therefore $\psi(c)$ is an involution outside $A_6$,
a contradiction.
\end{proof}

\section{Main results}

Throughout, $K$ is a field of characteristic~$2$. 

\subsection{\texorpdfstring{$A_n$ is GAR for $n\notin\{3,6\}$}
{An is GAR for n different from 3 and 6}}

Let $n\in\mathbb N$ with $n\geq4$ and set
$m=\lfloor n/2\rfloor$. Let $a_0,\ldots,a_{m-1},s$ be
algebraically independent over $K$. Set $\boldsymbol a=(a_0,\ldots,a_{m-1}), k=K(\boldsymbol a)$, and $E=k(s)$. Let $g(X)$ be the general polynomial of degree $m$ (e.g., \cite[p.~609]{DummitFoote}):
\[
g(X)=X^m+a_{m-1}X^{m-1}+\cdots+a_0.
\]
Define the polynomial
\[
f_s(X)=\begin{cases}
Xg(X)^2+s,& \textnormal{if $n$ is odd},\\
g(X)^2+sX,& \textnormal{if $n$ is even}.
\end{cases}
\]
Notice that $f_s(X)$ has degree $n$. Let $F$ be its splitting field over $E$.

We shall use the following standard fact (e.g., \cite[\S~13.2, Exercise~18(a)]{DummitFoote}): 

\begin{proposition}\label{p1}
Let $L$ be a field, $Q(X)\in L[X]$ a nonconstant polynomial, and $t$ transcendental over $L$. Then the polynomial $Q(X)+t$ is irreducible over $L(t)$.
\end{proposition}

\begin{lemma}\label{ldl}
The polynomial $f_s(X)$ is separable and $\operatorname{Gal}(f_s,E)$ is doubly transitive.
\end{lemma}

\begin{proof}
We have
\[
f_s'(X)=
\begin{cases}
g(X)^2,&\textnormal{if $n$ is odd},\\
s,&\textnormal{if $n$ is even}.
\end{cases}
\]
If $n$ is odd, then $f_s-Xf_s'=s$, while if $n$ is even,
then $f_s'=s$. Since $s\in E^\times$, it follows in both
cases that $\gcd(f_s,f_s')=1$. Thus, $f_s(X)$ is separable. Set $M=K(a_1^2,\ldots,a_{m-1}^2)$ and define
\[
P(X)=
\begin{cases}
\displaystyle X^{2m+1}+\sum_{j=1}^{m-1}a_j^2X^{2j+1},
& \textnormal{if $n$ is odd},\\[6pt]
\displaystyle X^{2m}+\sum_{j=1}^{m-1}a_j^2X^{2j},
& \textnormal{if $n$ is even}.
\end{cases}
\]
Then $P(X)\in M[X]$ is monic of degree $n$, and $f_s(X)=P(X)+bX+c$, where
\[
b=
\begin{cases}
a_0^2, & \text{if $n$ is odd},\\
s,     & \text{if $n$ is even},
\end{cases}
\qquad
c=
\begin{cases}
s,     & \text{if $n$ is odd},\\
a_0^2, & \text{if $n$ is even}.
\end{cases}
\]
Set $M_0=M(b,c)$. Since $b$ and $c$ are algebraically independent over $M$, the element $c$ is transcendental over $M(b)$. Taking $L=M(b), Q(X)=P(X)+bX$, and $t=c$ in Proposition~\ref{p1}, we conclude that $f_s(X)$ is irreducible over $M_0$. Hence, $\operatorname{Gal}(f_s,M_0)$ acts transitively on the roots of $f_s$. 

Let $\alpha$ be a root of $f_s(X)$. Since $\alpha$ is algebraic over $M_0$, we have
\[
\operatorname{trans.deg}(M_0(\alpha)/M) =\operatorname{trans.deg}(M_0/M)=2.
\]
As $c=P(\alpha)+b\alpha$, we have $M_0(\alpha)=M(b,\alpha)$. Hence, $b$ and $\alpha$ are algebraically independent over $M$. Moreover, subtracting $f_s(\alpha)=0$ from $f_s(X)$ gives
\[
\frac{f_s(X)}{X-\alpha} =\frac{P(X)-P(\alpha)}{X-\alpha}+b.
\]
The expression $\frac{P(X)-P(\alpha)}{X-\alpha}$ is a monic polynomial of degree $n-1$ in $M(\alpha)[X]$. Since $b$ is transcendental over $M(\alpha)$, taking $L=M(\alpha), Q(X)=\frac{P(X)-P(\alpha)}{X-\alpha}$, and $t=b$ in Proposition~\ref{p1}, we conclude that $\frac{f_s(X)}{X-\alpha}$ is irreducible over $M(\alpha)(b)=M_0(\alpha)$. Thus, the stabilizer of $\alpha$ in $\operatorname{Gal}(f_s,M_0)$ acts transitively on the remaining roots. By the previous paragraph, $\operatorname{Gal}(f_s,M_0)$ acts transitively on all roots. Thus, $\Gal(f_s,M_0)$ is doubly transitive.

Since $E=M_0(a_0,\ldots,a_{m-1})$ and $a_j^2\in M_0$ for every $j$,
the extension $E/M_0$ is purely inseparable. Let $L$ be the splitting
field of $f_s(X)$ over $M_0$. Since $f_s(X)$ is separable, $L/M_0$
is separable. By \cite[Lemma~3.1.5]{FJ}, $L$ and $E$ are linearly disjoint over $M_0$. By \cite[Corollary~3.1.2]{FJ}, $[LE:E]=[L:M_0]$. It follows that the restriction map
$\operatorname{Gal}(LE/E)\to\operatorname{Gal}(L/M_0)$
is an isomorphism.
Since $LE$ is the splitting field of $f_s(X)$ over $E$ and restriction preserves the action on the roots, $\operatorname{Gal}(f_s,E)$ is doubly transitive.
\end{proof}

\begin{lemma}\label{lem:symmetric}
The extension $F/K$ is regular and $\Gal(F/E)\cong S_n$.
\end{lemma}

\begin{proof}
Let $r_1,\ldots,r_m$ be the roots of $g$ in $\tilde{k}$. Since $a_0,\ldots,a_{m-1}$ are algebraically independent over $K$, by \cite[p.~609]{DummitFoote}, the roots $r_1,\ldots,r_m$ are also algebraically independent over $K$. In particular, they are nonzero and pairwise distinct. For each $i$, let $g_i(X)=\frac{g(X)}{X-r_i}$, and
\[
U_i(Y)=
\begin{cases}
(r_i+Y)g_i(r_i+Y)^2, & \text{if $n$ is odd},\\
g_i(r_i+Y)^2, & \text{if $n$ is even},
\end{cases}
\qquad
Z_i(Y)=
\begin{cases}
1, & \text{if $n$ is odd},\\
r_i+Y, & \text{if $n$ is even}.
\end{cases}
\]
Since $g(r_i+Y)=Yg_i(r_i+Y)$, we have
\begin{equation}\label{fs1}
f_s(r_i+Y)=Y^2U_i(Y)+s Z_i(Y).
\end{equation}
Thus, $f_s(r_i+Y)\equiv Y^2U_i(Y) \pmod s$. Since $g_i(r_i)=\prod_{j\ne i}(r_i-r_j)\ne0$ and $r_i\ne0$,
we have $U_i(0)\ne0$. Thus, $Y^2$ and $U_i(Y)$ are relatively
prime monic polynomials in $\tilde{k}[Y]$. By Hensel's lemma (e.g., \cite[Proposition~4.5.2(b)]{FJ}), applied in the complete discrete
valuation ring $\tilde{k}[[s]]$, there exist unique monic polynomials
$Q_i,H_i\in\tilde{k}[[s]][Y]$ of degrees $2$ and $n-2$,
respectively, such that
\begin{equation}\label{ef1}
f_s(r_i+Y)=Q_i(Y)H_i(Y)
\end{equation}
and
\begin{equation}\label{po1}
Q_i(Y)\equiv Y^2\pmod{s},
\qquad
H_i(Y)\equiv U_i(Y)\pmod{s}.
\end{equation}
Write 
\begin{equation}\label{QQ}
Q_i(Y)=Y^2+b_i(s)Y+c_i(s),
\end{equation}
with
$b_i(s),c_i(s)\in\tilde{k}[[s]]$. By \eqref{po1},
$b_i(0)=c_i(0)=0$. Hence,
\begin{equation}\label{e9}
b_i(s)=B_i s+s^2R_i(s),\qquad
c_i(s)=A_i s+s^2S_i(s),
\end{equation}
where $A_i,B_i\in\tilde{k}$ and $R_i(s),S_i(s)\in\tilde{k}[[s]]$. By \eqref{fs1} and \eqref{ef1},
\[
Y^2U_i(Y)+s Z_i(Y)=Q_i(Y)H_i(Y).
\]
Comparing the coefficients of $s$ on both sides of the equation and reducing modulo $Y^2$, we obtain
\begin{equation}\label{e8}
Z_i(Y)\equiv (A_i+B_iY)U_i(Y)\pmod{Y^2}.
\end{equation}
Set $d_i=g_i(r_i)$. Since $K$ has characteristic $2$, we have
$g_i(r_i+Y)^2\equiv d_i^2\pmod{Y^2}$.
Using the definitions of $U_i(Y)$ and $Z_i(Y)$, \eqref{e8} becomes, for odd $n$,
\[
d_i^2\bigl(r_iA_i+(A_i+r_iB_i)Y\bigr)
\equiv 1\pmod{Y^2}.
\]
Comparing the constant and linear coefficients and using $d_i\neq0$, we obtain
$r_iA_id_i^2=1$ and $A_i+r_iB_i=0$.
Similarly, if $n$ is even, \eqref{e8} becomes
\[
d_i^2(A_i+B_iY)\equiv r_i+Y\pmod{Y^2}.
\]
Hence, $A_id_i^2=r_i$ and $B_id_i^2=1$.
Thus, in both cases,
\begin{equation}\label{eq:relation}
A_i=r_iB_i,\qquad
B_i=
\begin{cases}
\frac{1}{r_i^2d_i^2}, & \text{if $n$ is odd},\\
\frac{1}{d_i^2}, & \text{if $n$ is even}.
\end{cases}
\end{equation}
Let $y_i$ be a root of $Q_i(Y)$. Since $B_i\ne0$, we have
$b_i(s)\ne0$. Set $z_i=\frac{y_i}{b_i(s)}$. Dividing $Q_i(y_i)=0$
by $b_i(s)^2$ shows that $z_i$ solves the equation
\begin{equation}\label{ezi}
Z^2+Z=\frac{c_i(s)}{b_i(s)^2}.
\end{equation}
Since the characteristic is $2$, the other solution is $z_i+1$.
Thus, the two roots of $Q_i(Y)$ are \begin{equation}\label{er1}
b_i(s)z_i,\qquad
b_i(s)(z_i+1). 
\end{equation}
Let $\varepsilon=3$ if $n$ is odd and $\varepsilon=1$ if $n$ is even. By \eqref{e9} and \eqref{ezi}, we have
\begin{equation}\label{ez2}
z_i^2+z_i=\frac{c_i(s)}{b_i(s)^2}=\frac{C_i}{s}+T_i(s),
\qquad T_i(s)\in\tilde{k}[[s]],
\end{equation}
where
\begin{equation}\label{eq:ci}
C_i=\frac{A_i}{B_i^2}=
r_i^\varepsilon d_i^2=r_i^\varepsilon\prod_{j\ne i}(r_i^2+r_j^2).
\end{equation}
We claim that $C_1,\ldots,C_m$ are linearly independent over
$\mathbb F_2$. Indeed, since $r_1,\ldots,r_m$ are algebraically independent
over $K$, we may compare monomials in $K[r_1,\ldots,r_m]$.
For each $i$, the monomial $r_i^{\varepsilon+2(m-1)}$ occurs with coefficient $1$ in $C_i$, and in no $C_j$ with $j\ne i$, since every monomial
of $C_j$ is divisible by $r_j$. Hence, in any relation
$\sum_{j=1}^m\lambda_j C_j=0$ with $\lambda_j\in\mathbb F_2$,
comparison of the coefficient of $r_i^{\varepsilon+2(m-1)}$ gives
$\lambda_i=0$ for every $i$.

Set $N=\tilde{k}((s))$ and $L=N(z_1,\ldots,z_m)$. We claim that the  splitting field of $f_s(X)$ over $N$ is $L$. Indeed, by \eqref{er1}, the two
roots of $Q_i(X-r_i)$ are
$r_i+b_i(s)z_i$ and $r_i+b_i(s)(z_i+1)$. By \eqref{ef1}, each $Q_i(X-r_i)$ divides $f_s(X)$. By \eqref{po1},
its reduction modulo $s$ is $(X-r_i)^2$. Since the $r_i$ are pairwise
distinct, these reductions are pairwise coprime. Hence, the monic
polynomials $Q_i(X-r_i)$ are pairwise coprime in $N[X]$, and their product, of degree $2m$, divides $f_s(X)$. If $n=2m$, this accounts for all the roots of $f_s(X)$. If $n=2m+1$, the quotient
\begin{equation}\label{fsq}
\frac{f_s(X)}{\prod_{i=1}^m Q_i(X-r_i)}
\end{equation}
is a monic polynomial of degree one in $N[X]$. Thus, the remaining root of $f_s(X)$ belongs to $N$. Thus, all roots of $f_s(X)$ belong to $L$. Conversely, for each $i$, the splitting field of $f_s(X)$ over $N$
contains the root $r_i+b_i(s)z_i$. Since $r_i\in N$ and
$b_i(s)\in N^\times$, it also contains
\[
z_i=\frac{(r_i+b_i(s)z_i)-r_i}{b_i(s)}.
\]
Hence, it contains $L=N(z_1,\ldots,z_m)$, and equality follows.

We claim that $\Gal(L/N)\cong\mathbb F_2^m$. By \eqref{ez2}, each
$\sigma\in\Gal(L/N)$ sends $z_i$ to $z_i+\epsilon_i(\sigma)$ for
some $\epsilon_i(\sigma)\in\mathbb F_2$. Thus, the map
\[
\Gal(L/N)\to\mathbb F_2^m,\qquad
\sigma\mapsto
(\epsilon_1(\sigma),\ldots,\epsilon_m(\sigma))
\]
is a homomorphism. Since $L=N(z_1,\ldots,z_m)$, the map is injective. Let $H$ denote its image and assume that $H$ is a proper subgroup of $\mathbb F_2^m$.
Since every additive subgroup of $\mathbb F_2^m$ is an
$\mathbb F_2$-subspace, there is a nonzero linear form
$\ell:\mathbb F_2^m\to\mathbb F_2$ that vanishes on $H$. Thus, there is a nonempty subset $I\subseteq\{1,\ldots,m\}$ such that
$\ell(x_1,\ldots,x_m)=\sum_{i\in I}x_i$. Hence, for every $\sigma\in\Gal(L/N)$, we have
$\sum_{i\in I}\epsilon_i(\sigma)=0$.
Set $z=\sum_{i\in I}z_i$. Then, for every $\sigma\in\Gal(L/N)$,
\[
\sigma(z)=\sum_{i\in I}\sigma(z_i)
=\sum_{i\in I}\bigl(z_i+\epsilon_i(\sigma)\bigr)
=z.
\]
Thus, $z\in N$. By \eqref{ez2},
\[
z^2+z=\sum_{i\in I}(z_i^2+z_i)
=\frac{\sum_{i\in I}C_i}{s}+\sum_{i\in I}T_i(s).
\]
The lowest exponent of $s$ on the right is $-1$, since
$\sum_{i\in I}C_i\ne0$ and each $T_i(s)$ belongs to $\tilde{k}[[s]]$.
Thus, $z$ must contain a negative power of $s$. Let $-d$ be its lowest exponent, with $d\in\mathbb N$. Then the lowest exponent of $s$ in $z^2$ is $-2d$. Since $-2d<-d$, this term does not vanish in $z^2+z$.
Hence, $-2d=-1$, a contradiction. Thus, $H=\mathbb F_2^m$. 

We now prove that $\Gal(F/E)\cong S_n$. Choose an $E$-embedding of $F$ into $\tilde N$ and identify $F$ with its image. Then $L=FN$, and restriction gives
an injective homomorphism $\Gal(L/N)\to\Gal(F/E)$  preserving the action on the roots. Since $\Gal(L/N)\cong\mathbb F_2^m$, the vector $(1,0,\ldots,0)$ corresponds to an automorphism of $L/N$ that interchanges the two roots of $Q_1(X-r_1)$ and fixes every other root of $f_s(X)$. 
Hence, $\Gal(F/E)$ contains a transposition.
Since, by Lemma~\ref{ldl}, its action is doubly transitive, $\Gal(F/E)\cong S_n$.

Since $\tilde K/K$ is algebraic, the parameters
$a_0,\ldots,a_{m-1},s$ remain algebraically independent
over $\tilde K$. Moreover, $F\tilde K$ is the splitting
field of $f_s(X)$ over $E\tilde K=
\tilde K(\boldsymbol a,s)$.
Applying the preceding argument over $\tilde K$, we obtain
\[
 n!=[F\tilde K:E\tilde K]\leq[F:E]\leq n!.
\]
Thus, $\Gal(F/E)\cong S_n$. By \cite[Corollary~3.1.2]{FJ}, $[F\tilde K:E\tilde K]=[F:E]$ implies that $F$ and $E\tilde K$ are linearly disjoint over $E$. By \cite[Example~20.11]{Morandi}, since $E/K$ is
purely transcendental, $E$ and $\tilde K$ are linearly disjoint over $K$. Applying
\cite[Theorem~20.12]{Morandi} to the tower $K\subseteq E\subseteq F$,
we conclude that $F$ and $\tilde K$ are linearly disjoint over
$K$. Hence, $F/K$ is regular.
\end{proof}

\begin{lemma}\label{l20}
There exist $C,D\in k$, with $C\ne0$, and $u\in F$ such that
\[
F^{A_n}=k(u)
\qquad\text{and}\qquad
u^2+u=\frac{C}{s}+D.
\]
In particular, $E=k(u^2+u)$ and $a_0,\ldots,a_{m-1},u$ are
algebraically independent over $K$. The nontrivial automorphism
of $F^{A_n}/E$ sends $u$ to $u+1$.
\end{lemma}

\begin{proof}
We retain the notation from the local calculation in
the proof of Lemma~\ref{lem:symmetric}. By Lemma~\ref{lem:symmetric}, $\Gal(F/E)\cong S_n$.
Let $\alpha_1,\ldots,\alpha_n$ be the roots of $f_s(X)$, and set
\[
\beta=\sum_{i<j}\frac{\alpha_i}{\alpha_i+\alpha_j}.
\]
By \cite{Berlekamp}, $F^{A_n}=E(\beta)$, and by
\cite[(2')]{Berlekamp},
\begin{equation}\label{eq:berl-beta}
\beta^2+\beta=\operatorname{Berl}(f_s).
\end{equation}

We claim that $\operatorname{Berl}(f_s)\in k[s^{-1}]$. Let $d=n$ if
$n$ is odd and $d=n-1$ if $n$ is even. Choose a root $t$ of $X^d-s^{-1}$ in $\tilde E$, so that $st^d=1$.
Set $G(X)=t^m g(X/t)$ and $F_s(X)=t^nf_s(X/t)$. Then
\[
F_s(X)=
\begin{cases}
XG(X)^2+1, & \text{if $n$ is odd},\\
G(X)^2+X,  & \text{if $n$ is even}.
\end{cases}
\]
The roots of $F_s(X)$ are $t\alpha_1,\ldots,t\alpha_n$. Furthermore, if $n$ is even, then $F_s'(X)=1$, and if $n$ is odd, then
$F_s'(t\alpha_i)=G(t\alpha_i)^2=(t\alpha_i)^{-1}$ and
$\prod_{i=1}^n(t\alpha_i)=F_s(0)=1$. Thus, in both
cases, $\operatorname{disc}(F_s)=\prod_{i=1}^n F_s'(t\alpha_i)=1$. Now, $\operatorname{Berl}(f_s)=\operatorname{Berl}(F_s)$. By
\cite[pp.\ 2--3]{Carmon}, the product
$\operatorname{disc}(F_s)\operatorname{Berl}(F_s)$ is a polynomial in the coefficients of $F_s(X)$. Since $F_s\in k[t][X]$ and
$\operatorname{disc}(F_s)=1$, we obtain
$\operatorname{Berl}(f_s)\in k[t]$. Since
$\operatorname{Berl}(f_s)\in k(s)=k(t^d)$, it follows that
\[
\operatorname{Berl}(f_s)\in k[t]\cap k(t^d)=k[t^d]=k[s^{-1}].
\]
Here we used the fact that $k[t]$ is integral over
$k[t^d]$ and that $k[t^d]$ is integrally closed.

Set $P_i(X)=Q_i(X-r_i)$. By \eqref{QQ},
\[
P_i(X) = X^2+b_i(s)X+r_i^2+r_i b_i(s)+c_i(s).
\]
By \eqref{e9} and \eqref{eq:relation},
\begin{align}
r_i b_i(s)+c_i(s) &\equiv 0\pmod{s^2},\label{pp1}\\
\left(\frac{b_i(s)}{s}\right)^2 &\equiv B_i^2\pmod{s^2}\label{pp2}.
\end{align}
By the quadratic formula for the Berlekamp discriminant
(e.g., \cite[p.\ 3]{Carmon}), 
\[
\operatorname{Berl}(P_i) =\frac{r_i^2+r_i b_i(s)+c_i(s)}{b_i(s)^2}.
\]
Thus, by \eqref{pp1}, \eqref{pp2}, \eqref{eq:relation}, and \eqref{eq:ci},
$s^2\operatorname{Berl}(P_i) \equiv C_i^2\pmod{s^2}$. Thus,
\[
\operatorname{Berl}(P_i)-\frac{C_i^2}{s^2}\in \tilde{k}[[s]].
\]
Set $C=\sum_{i=1}^m C_i$. By \eqref{eq:ci}, $C$ is a symmetric
polynomial in the roots of $g$. Thus, $C\in k$. The $\mathbb F_2$-linear
independence of the $C_i$ implies that $C\ne0$. Since $C^2=\sum_{i=1}^m C_i^2$,
\begin{equation}\label{cc}
\sum_{i=1}^m\operatorname{Berl}(P_i)-\frac{C^2}{s^2}
\in\tilde{k}[[s]].
\end{equation}
Recall that $L$ is the splitting field of $f_s(X)$ over
$\tilde{k}((s))$. Let $\mathcal O_L$ be the valuation ring of $L$
for the extension of the $s$-adic valuation. Since $f_s(X)$ is
monic over $\tilde{k}[[s]]$, all its roots belong to $\mathcal O_L$. By \eqref{po1}, $P_i(X)\equiv (X-r_i)^2\pmod{s}$ and therefore both roots of $P_i(X)$ reduce to $r_i$. If $n$ is odd, let
\[
H(X)=\frac{f_s(X)}{\prod_{i=1}^m P_i(X)}.
\]
By \eqref{fsq}, $H$ is monic and linear. Since the divisor is
monic, $H\in\tilde{k}[[s]][X]$. Hence,
\[
Xg(X)^2\equiv H(X)\prod_{i=1}^m(X-r_i)^2
             =H(X)g(X)^2\pmod{s}.
\]
Since $g(X)^2\ne0$ and $\tilde{k}[X]$ is an integral domain,
cancellation gives $H(X)\equiv X\pmod{s}$.
Writing $H(X)=X-\gamma$, we conclude that
$\gamma\equiv0\pmod{s}$. Let $\alpha,\alpha'$ be roots of different factors, and let $r,r'$
be the corresponding residues, with $0$ assigned to the linear
factor in odd degree. Then $r\ne r'$ and
\[
(\alpha-r)^2\equiv(\alpha'-r')^2\equiv0\pmod{s}.
\]
Hence, 
\[
(\alpha+\alpha')^2\equiv(r+r')^2\pmod{s}.
\]
Since $r+r'\ne0$, the right-hand side is a unit. Thus, for roots $\alpha,\alpha'$ of different factors, we have
\begin{equation}\label{eq:cross-pair}
\frac{\alpha\alpha'}{(\alpha+\alpha')^2}\in\mathcal O_L.
\end{equation}
By definition, $\operatorname{Berl}(f_s)$ is the sum of
$\alpha\alpha'/(\alpha+\alpha')^2$ over all unordered pairs of
distinct roots of $f_s(X)$. For each $i$, the pair of roots of $P_i(X)$ contributes exactly $\operatorname{Berl}(P_i)$. By \eqref{eq:cross-pair},
\[
\operatorname{Berl}(f_s)-\sum_{i=1}^m\operatorname{Berl}(P_i)
=
\sum_{\substack{\{\alpha,\alpha'\}\\
                 \text{roots of different factors}}}
\frac{\alpha\alpha'}{(\alpha+\alpha')^2}
\in\mathcal O_L.
\]
By \eqref{cc}, since $\tilde{k}[[s]]\subseteq\mathcal O_L$, we have
\[
\operatorname{Berl}(f_s)-\frac{C^2}{s^2}
=
\left(\operatorname{Berl}(f_s)-\sum_{i=1}^m\operatorname{Berl}(P_i)\right)
+
\left(\sum_{i=1}^m\operatorname{Berl}(P_i)-\frac{C^2}{s^2}\right)
\in\mathcal O_L.
\]
By the previous part, $\operatorname{Berl}(f_s)\in k[s^{-1}]$. Since $C\in k$, we have 
\[
\operatorname{Berl}(f_s)-\frac{C^2}{s^2}
\in k[s^{-1}].
\]
Since $\mathcal O_L\cap k[s^{-1}]=k$, there exists $D\in k$ such that
\begin{equation}\label{eq:berlekamp}
\operatorname{Berl}(f_s)=\frac{C^2}{s^2}+D.
\end{equation}

Set $u=\beta+C/s$. Then $u\in F$. By \eqref{eq:berl-beta} and
\eqref{eq:berlekamp},
\[
u^2+u
=\beta^2+\beta+\frac{C^2}{s^2}+\frac{C}{s}
=D+\frac{C}{s}.
\]
Since $C\ne0$, we have $s=C/(u^2+u+D)$. Hence
\[
E=k(s)=k(u^2+u),\qquad F^{A_n}=E(\beta)=E(u)=k(u).
\]
Since $s\in k(u)$ is transcendental over $k$, so is $u$.
As $k=K(a_0,\ldots,a_{m-1})$ and the $a_j$ are algebraically
independent over $K$, the elements $a_0,\ldots,a_{m-1},u$
are algebraically independent over $K$.

Finally, $F^{A_n}/E$ is quadratic, and the roots of the minimal
polynomial $X^2+X+u^2+u\in E[X]$ of $u$ are $u$ and $u+1$.
Thus, the nontrivial automorphism of $F^{A_n}/E$ sends $u$ to $u+1$.
\end{proof}

\begin{lemma}\label{lem:descent}
With the notation of Lemma~\ref{l20}, every extension $E'$ of $E$
satisfying
$E'\Ksep=\Ksep(\boldsymbol a,u)$ is purely transcendental over $E'\cap\Ksep$.
\end{lemma}

\begin{proof}
Set $M=\Ksep(\boldsymbol a,u)$, $K'=E'\cap\Ksep$, and
$H=\Gal(M/E')$. Since $M=E'\Ksep$, the extension $M/E'$ is
Galois. By \cite[(1.6e)]{FJ},
$H\cong\Gal(\Ksep/K')$ via restriction. For $\sigma\in\Gal(\Ksep/K')$, denote its
lift to $H$ by $\tilde{\sigma}$. Since
$E=K(\boldsymbol a,u^2+u)\subseteq E'$, every $\tilde{\sigma}$
fixes $\boldsymbol a$ and sends $u$ to $u$ or $u+1$. Thus, there exists a homomorphism $\chi:\Gal(\Ksep/K')\to\mathbb F_2$ such that
$\tilde{\sigma}(u)=u+\chi(\sigma)$.
Under the above restriction isomorphism, $\ker\chi$
corresponds to $\Gal(M/E'(u))$, which is open since
$[E'(u):E']\leq2$. Hence, $\chi$ is continuous.
Since $\mathbb F_2\subseteq\Ksep$ is fixed pointwise
by $\Gal(\Ksep/K')$, the map $\chi$ is a continuous
additive cocycle. By additive Hilbert~90
\cite[Proposition~1.3.15(i)]{Poonen}, there exists
$b\in\Ksep$ such that
\[
 \sigma(b)-b=\chi(\sigma)
 \qquad(\sigma\in\Gal(\Ksep/K')).
\]

Set $v=u+b$. For every $\sigma\in\Gal(\Ksep/K')$,
\[
\tilde{\sigma}(v)
=\tilde{\sigma}(u)+\sigma(b)
=u+\chi(\sigma)+b+\chi(\sigma)=v.
\]
Hence, $v\in M^H=E'$ and therefore
$K'(\boldsymbol a,v)\subseteq E'$. Moreover, $M=\Ksep(\boldsymbol a,v)$.
Set $J=\Gal(M/K'(\boldsymbol a,v))$. Then
the restriction $J\to\Gal(\Ksep/K')$ is injective. Since $H\subseteq J$ and $H\cong\Gal(\Ksep/K')$, we have $J=H$. Hence, $E'=K'(\boldsymbol a,v)$. By Lemma~\ref{l20}, $\boldsymbol a,u$ are algebraically independent
over $K$, hence over the algebraic extension $\Ksep$. Since
$v=u+b$ with $b\in\Ksep$, the same holds for $\boldsymbol a,v$.
Thus $E'=K'(\boldsymbol a,v)$ is purely transcendental over $K'$.
\end{proof}

\begin{theorem}
Let $n\in\mathbb N$ with $n\notin\{3,6\}$. Then $A_n$ is \textnormal{GAR} over $K$.
\end{theorem}

\begin{proof}
For $n=1,2$, we have $A_n=\{1\}$. Let $t$ be transcendental over $K$ and set
$F=K(t)$. Then condition~(a) of Definition~\ref{d1} holds trivially.
For condition~(b), let $E'$ be an extension of $K(t)$ such that
$E'\Ksep=\Ksep(t)$. Set $K'=E'\cap\Ksep$ and $M=\Ksep(t)$.
We have $K'(t)\cap\Ksep=K'$.
By \cite[(1.6e)]{FJ}, via restriction,
\[
\Gal(M/E')\cong \Gal(\Ksep/K')\cong\Gal(M/K'(t)).
\]
Thus, $E'=K'(t)$ and therefore $E'$ is purely transcendental over $K'$.

Assume now that $n\geq4$ and $n\ne6$.
By Lemma~\ref{lem:symmetric} and
\cite[Section~2.4.1]{Wilson}, we have
\[
 \Gal(F/E)\cong S_n\cong\Aut(A_n),
\]
with $A_n$ corresponding to $\Inn(A_n)$. Hence, $F^{\Aut(A_n)}=E$. By Lemma~\ref{l20},
$F^{A_n}=K(\boldsymbol{a},u)$ and $E=k(u^2+u)$. Furthermore, $F$ is a finite extension of $K(\boldsymbol{a},u)$, regular over $K$. Thus, condition (a) of Definition~\ref{d1} is satisfied. Now let $E'/E$ be an extension satisfying $E'\Ksep=\Ksep(\boldsymbol{a},u)$.
By Lemma~\ref{lem:descent}, $E'$ is purely transcendental over
$E'\cap\Ksep$. This verifies condition {\rm(b)}.
Consequently, $A_n$ is GAR over $K$.
\end{proof}

\begin{remark}
The group $A_3\cong C_3$ has nontrivial center and hence is excluded
by Definition~\ref{d1}. For $n=6$, the obstruction in the preceding
proof occurs in condition~\textnormal{(a)}: the conjugation action
of $S_6$ on $A_6$ gives a subgroup of index~$2$ in $\Aut(A_6)$.
The case $n=6$ is treated in the following subsection.
\end{remark}

\subsection{\texorpdfstring{$A_6$ is GAR over $K$}
{A6 is GAR over K}}

\begin{lemma}\label{lem:reduction}
Let $L$ be a discretely valued field with valuation ring
$\mathcal O_L$ and residue field $\kappa$.
Let $h(X)\in\mathcal O_L[X]$ be monic with separable
reduction $\overline h(X)\in\kappa[X]$.
Then
\[
 \Gal(\overline h,\kappa)\hookrightarrow\Gal(h,L).
\]
If, moreover, $L$ is Henselian, the splitting field
of $h$ over $L$ is unramified, its residue field is
the splitting field of $\overline h$ over $\kappa$,
and reduction induces an isomorphism
\[
 \Gal(h,L)\cong\Gal(\overline h,\kappa).
\]
\end{lemma}

\begin{proof}
Let $M=L(\alpha_1,\ldots,\alpha_n)$ be the splitting
field of $h$ over $L$, and let $v$ be an extension
of the valuation of $L$ to $M$.
Since $h$ is monic and $\overline h$ is separable,
the minimal polynomial of each $\alpha_i$ over $L$
is monic and integral with separable reduction.
Thus, by \cite[Lemma~2.3.4 and its proof]{FJ},
each extension $L(\alpha_i)/L$ is unramified, with
residue field $\kappa(\overline\alpha_i)$.
By successive applications of \cite[Lemma~2.5.8]{FJ},
we obtain
\[
 \overline M=\kappa(\overline\alpha_1,\ldots,
 \overline\alpha_n).
\]
Thus, $\overline M$ is the splitting field of
$\overline h$ over $\kappa$.
Since the $\overline\alpha_i$ are distinct, reduction
is injective on the decomposition group $G_v$.
By \cite[Section~2.3]{FJ},
\[
 |G_v|=e(v)[\overline M:\kappa].
\]
Hence, $e(v)=1$ and
\[
 \Gal(\overline h,\kappa)\cong G_v
 \leq\Gal(h,L).
\]
If $L$ is Henselian, then $G_v=\Gal(h,L)$,
and the assertion follows.
\end{proof}

Let $D,T$ be algebraically independent over $K$
and set $E=\mathbb F_2(D,T)$.
Let $F$ be the splitting field over $E$ of
\begin{equation}\label{eq:decic}
 f(X,D,T)=X^{10}+(D+1)X^6+DX^4+D^2TX^2+DX+1+D^2.
\end{equation}
Since $\frac{\partial f}{\partial X}=D\ne0$, we have
$\gcd(f,\frac{\partial f}{\partial X})=1$.
Thus, $f$ is separable in $X$ and therefore $F/E$ is Galois. Recall that $\Aut(A_6)/\Inn(A_6)\cong C_2\times C_2$ and
 $\Aut(S_6)\cong\Aut(A_6)$
(e.g., \cite[p.~4]{Atlas} and
\cite[Section~2.4]{Wilson}).

\begin{lemma}\label{lem:upper}
The group $\Gal(F/E)$ embeds in $\Aut(A_6)$, and there
exist $r,y\in F$ such that
\[
 r^2+r=T,\qquad y^2+y=D+(D^2+1)T.
\]
\end{lemma}

\begin{proof}
Set
\[
 P(a,X)=(X+8)(X-1)^4+4a(X+2)(X-1)^2+2a^2X.
\]
By \cite[Theorem~8.1 and the paragraph preceding
Corollary~8.2]{Malle}, the polynomial
\[
 P(a,X)^2+t(X^2+8)
\]
has Galois group $\Aut(S_6)$ over $\mathbb Q(a,t)$
and Galois group $S_6$ over
$\mathbb Q(a,t)(\sqrt{-t})$.
Consequently, its splitting field over $\mathbb Q(a,t)$
contains $\sqrt{-t}$. Let $\lambda=\sqrt{2}$ and let $L$ be the
Henselization of the rational function field
$\mathbb Q_2(\lambda)(A,T)$ with respect to the Gauss
valuation. Let $\kappa=\mathbb F_2(\overline A,\overline T)$ be the corresponding residue field. Set
\[
 a=\lambda^{-1}+A,\qquad c=2a^2-12a-31,\qquad
 t=c^2(4T-1),\qquad X=\lambda Z.
\]
Since $\mathbb Q_2(\lambda)(a,t)
=\mathbb Q_2(\lambda)(A,T)$,
the elements $a,t$ are algebraically independent
over $\mathbb Q$.
Define
\[
 Q(Z)=\frac{P(a,\lambda Z)-c\lambda Z}{\lambda^5},\qquad H(Z)=\frac{P(a,\lambda Z)^2+t(\lambda^2Z^2+8)}
      {\lambda^{10}}.
\]
A direct computation gives
\[
 H(Z)
 =
 Q(Z)^2+\frac c2 ZQ(Z)
 +\left(\frac c2\right)^2(TZ^2+4T-1).
\]
Since $\lambda^2=2$ and $a=\lambda^{-1}+A$, we have
\[
 \frac c2=A^2-6A-15+\lambda(A-3)
\]
and
\[
 Q(Z)=Z^5+2\lambda Z^4+(\lambda+2A-13)Z^3
 +11\lambda Z^2+1+\lambda(A+1).
\]
Thus, $c/2$ and the coefficients of $Q(Z)$ are integral,
with reductions
\[
 \overline{c/2}=(\overline A+1)^2,\qquad
 \overline{Q(Z)}=Z^5+Z^3+1.
\]
Hence the polynomial
\[
 Q(Z)^2+\frac c2 ZQ(Z)
 +\left(\frac c2\right)^2(TZ^2+4T-1)
\]
is monic and integral, with reduction
\[
 (Z^5+Z^3+1)^2
 +(\overline A+1)^2Z(Z^5+Z^3+1)
 +(\overline A+1)^4(\overline T Z^2+1).
\]
Since $(\overline A+1)^2$ and $\overline T$ are
algebraically independent over $\mathbb F_2$, we may
identify $E$ with a subfield of $\kappa$ via
\[
 D\mapsto(\overline A+1)^2,\qquad
 T\mapsto\overline T.
\]
Under this identification, we have $\overline H(Z)=f(Z)$.
Let $M$ be the splitting field of $H(Z)$ over $L$. Since $X=\lambda Z$, the field $M$ is also the
splitting field of $P(a,X)^2+t(X^2+8)$ over $L$.
Thus, by \cite[(1.6e)]{FJ}, $\Gal(M/L)$ embeds
into the Galois group of this polynomial over
$\mathbb Q(a,t)$, which is isomorphic to
$\Aut(S_6)\cong\Aut(A_6)$.
Moreover, $\sqrt{-t}\in M$.
Since $L$ is Henselian and $\overline H(Z)=f(Z)$
is separable, by Lemma~\ref{lem:reduction}, the extension
$M/L$ is unramified, with residue field $F\kappa$, and
\[ \Gal(M/L)\cong\Gal(F\kappa/\kappa).
\]
Since $\kappa=E(\overline A)$ and
$\overline A^{\,2}=D+1\in E$, the extension $\kappa/E$
is purely inseparable. Consequently,
\[
 \Gal(F/E)\cong\Gal(F\kappa/\kappa)
 \cong\Gal(M/L)\hookrightarrow\Aut(A_6).
\]
Since $\overline{c/2}=(\overline A+1)^2\ne0$,
we have $c\in L^\times\subseteq M^\times$.
Since $\sqrt{-t}\in M$, we have
\[
 R=\frac{1-\sqrt{-t}/c}{2}\in M.
\]
By the definition of $t$,
\[
 R^2-R=\frac{-t/c^2-1}{4}=-T.
\]
Thus, $R$ is integral.

Next, consider the polynomial
\[
 g(X)=X^{10}+(D+1)X^6+DX^4+vX^2+DX+1+D^2
 \in\mathbb Z[D,v][X].
\]
Let $\Delta=\disc_X(g)$. In the Appendix we provide
Python code verifying that
\begin{equation}\label{edis}
 \Delta\equiv D^{10}
 +4(D^{11}+D^{10}v+D^8v)\pmod 8.
\end{equation}
Set $d=(A+1)^2$ and let $g_0(X)$ be the polynomial
obtained from $g(X)$ by substituting $D=d$ and
$v=d^2T$. Then $g_0(X)$ is monic and integral,
with reduction $f(X)$. Since $M$ is Henselian and $f(X)$ splits into
distinct linear factors over its residue field
$F\kappa$, Hensel's lemma implies that $g_0(X)$
splits over $M$.

Set $\Delta_0=\disc_X(g_0)$. Since
$\sqrt{\Delta_0}\in M$ and $\overline d=D\ne0$,
we have
\[
 Y=\frac{\sqrt{\Delta_0}/d^5-1}{2}\in M.
\]
By \eqref{edis}, we have
\[
 Y^2+Y=\frac{\Delta_0/d^{10}-1}{4}
 \in d+(d^2+1)T+2\mathcal O_L,
\]
where $\mathcal O_L$ is the valuation ring of $L$.
Thus, $Y$ is integral.

Set $r=\overline R$ and $y=\overline Y$.
Then $r,y\in F\kappa$ and, under the identification
of $E$ with a subfield of $\kappa$, we have
\[
 r^2+r=T,\qquad y^2+y=D+(D^2+1)T.
\]
Since $F\kappa/F$ is purely inseparable and both
$r$ and $y$ are separable over $F$, we have $r,y\in F$.
\end{proof}

\begin{lemma}\label{lem:quadratic}
Let $r,y\in F$ be as in Lemma~\ref{lem:upper}. Then
\[
 \Gal(K(D,T,r,y)/K(D,T))\cong C_2\times C_2.
\]
Let $w=y+(D+1)r$. Then $D,w$ are algebraically
independent over $K$, and
\[
 K(D,T,r,y)=K(D,w).
\]
\end{lemma}

\begin{proof}
By Proposition~\ref{p1}, the polynomial $X^2+X+T$
is irreducible over $K(D,T)$. Since $r^2+r=T$, we have
 $[K(D,r):K(D,T)]=2$.
Moreover, $r$ is transcendental over $K(D)$. Now,
\begin{equation}\label{w2w}
 w^2+w=D+(D^2+D)r.
\end{equation}
Since $D^2+D\ne0$, the element $D+(D^2+D)r$ is
transcendental over $K(D)$, and
 $K(D,r)=K(D,D+(D^2+D)r)$.
Hence, by Proposition~\ref{p1}, the polynomial
\[
 X^2+X+D+(D^2+D)r
\]
is irreducible over $K(D,r)$. Thus, $[K(D,r,w):K(D,r)]=2$. Since $T=r^2+r$
and $y=w+(D+1)r$, we have
$K(D,T,r,y)=K(D,r,w)$.
Hence,
\[
 [K(D,T,r,y):K(D,T)]
 =[K(D,r,w):K(D,r)][K(D,r):K(D,T)]=4.
 \]
Since $K(D,T,r,y)$ is the compositum of two separable
quadratic extensions of $K(D,T)$, it follows that
\[
 \Gal(K(D,T,r,y)/K(D,T))\cong C_2\times C_2.
\]
With \eqref{w2w} we obtain
\[
 K(D,T,r,y)=K(D,r,w)=K(D,w).
\]
Since $r$ is transcendental over $K(D)$, so is $w$.
Hence, $D,w$ are algebraically independent over $K$.
\end{proof}

\begin{lemma}\label{lem:group}
We have $\Gal(F/E)\cong\Aut(A_6)$ and, under this
identification, $F^{\Inn(A_6)}=\mathbb F_2(D,w)$.
Furthermore, the extension $F/\mathbb F_2$ is regular.
\end{lemma}

\begin{proof}
By Lemma~\ref{lem:upper}, we may identify $\Gal(F/E)$ with its image in $\Aut(A_6)$.
Let $\alpha\in\mathbb F_8$ satisfy $\alpha^3+\alpha+1=0$.
For $t\in\{0,1\}$ and $1\leq j\leq8$, set
\[
d_j(t)=\deg\gcd(f(X,\alpha,t),X^{8^j}-X).
\]
Writing $f(X,\alpha,t)=\prod_{i=1}^\ell p_i(X)$ as a
product of distinct monic irreducible polynomials over
$\mathbb F_8$, by \cite[Theorem~3.20]{LidlNiederreiter}
we have
\[
 d_j(t)=\sum_{\deg p_i\mid j}\deg p_i.
\]
In the Appendix we provide
Python code verifying the results presented in Table~\ref{tab:factor-degrees}.
\begin{table}[ht]
\centering
\[
\begin{array}{c|cccccccc|c}
t/j &1&2&3&4&5&6&7&8
&\text{Factor degrees}\\\hline
0&0&0&0&0&10&0&0&0&5,5\\
1&2&2&2&2&2&2&2&10&1,1,8
\end{array}
\]
\caption{The values of $d_j(t)$ and the corresponding
degrees of the irreducible factors of $f(X,\alpha,t)$
over $\mathbb F_8$.}
\label{tab:factor-degrees}
\end{table}

Fix $t\in\{0,1\}$. With respect to the $(T-t)$-adic
valuation of $E$, the residue field is $\mathbb F_2(D)$
and the reduction of $f(X,D,T)$ is $f(X,D,t)$.
Since
\[
 \frac{\partial}{\partial X}f(X,D,t)=D\ne0,
\]
Lemma~\ref{lem:reduction} gives
\[
 \Gal(f(X,D,t),\mathbb F_2(D))\hookrightarrow \Gal(F/E).
\]

Similarly, with respect to the $(D^3+D+1)$-adic
valuation of $\mathbb F_2(D)$, the residue field is
$\mathbb F_8$, and the reduction of $f(X,D,t)$ is
$f(X,\alpha,t)$. Since
\[
 \frac{\partial}{\partial X}f(X,\alpha,t)=\alpha\ne0,
\]
another application of Lemma~\ref{lem:reduction} gives
\[
 \Gal(f(X,\alpha,t),\mathbb F_8)
 \hookrightarrow\Gal(f(X,D,t),\mathbb F_2(D))
 \hookrightarrow \Gal(F/E).
\]
By Table~\ref{tab:factor-degrees},
\[
 \Gal(f(X,\alpha,0),\mathbb F_8)\cong C_5,
 \qquad
 \Gal(f(X,\alpha,1),\mathbb F_8)\cong C_8.
\]
Thus, $\Gal(F/E)$ contains elements of orders $5$ and $8$.
By \cite[p.~4]{Atlas}, $\Aut(A_6)/\Inn(A_6)\cong C_2\times C_2$. Thus, the quotient has exponent $2$. Hence, $\Gal(F/E)\cap \Inn(A_6)$ contains elements of orders $5$ and $4$. By \cite[p.~4]{Atlas}, $\Inn(A_6)\cong A_6$ and every maximal subgroup of $A_6$
is isomorphic to one of $A_5$, $S_4$ or $C_3^2\rtimes C_4$.
Since none of these groups contains elements of both
orders $5$ and $4$, we have $\Inn(A_6)\leq \Gal(F/E)$. By Lemma~\ref{lem:quadratic}, applied with
$K=\mathbb F_2$, and the fundamental theorem of
Galois theory, we have
\[
\Gal(F/E)/\Gal(F/E(r,y))\cong C_2\times C_2.
\]
Since $\Inn(A_6)$ is perfect and
$\Gal(F/E)/\Gal(F/E(r,y))$ is abelian, we have
\[
 \Inn(A_6)
 =[\Inn(A_6),\Inn(A_6)]
 \leq[\Gal(F/E),\Gal(F/E)]
 \leq\Gal(F/E(r,y)).
\] 
Since
\[
 \Inn(A_6)
 \leq\Gal(F/E(r,y))
 \leq\Gal(F/E)
 \leq\Aut(A_6)
\]
and
\[
 [\Aut(A_6):\Inn(A_6)]
 =[\Gal(F/E):\Gal(F/E(r,y))]=4,
\]
we obtain
\[
 \Gal(F/E)=\Aut(A_6),\qquad
 \Gal(F/E(r,y))=\Inn(A_6).
\]
Thus, $F^{\Inn(A_6)}=E(r,y)$. By Lemma~\ref{lem:quadratic} applied with $K=\mathbb F_2$, we have $E(r,y)=\mathbb F_2(D,w)$.
Set $k_0=F\cap\tilde{\mathbb F}_2$.
Since
\[
 [k_0:\mathbb F_2]=[k_0(D,T):E]\leq[F:E],
\]
the extension $k_0/\mathbb F_2$ is finite. Since $\Gal(k_0/\mathbb F_2)$ is cyclic and $\Inn(A_6)$ is perfect,
the restriction of $\Inn(A_6)$ to $k_0$ is trivial. Hence,
\[
 k_0\subseteq F^{\Inn(A_6)}=\mathbb F_2(D,w).
\]
Since $\mathbb F_2(D,w)/\mathbb F_2$ is purely
transcendental, we have
\[
 \mathbb F_2\subseteq k_0
 \subseteq\mathbb F_2(D,w)\cap\tilde{\mathbb F}_2
 =\mathbb F_2.
\]
Thus, $F\cap\tilde{\mathbb F}_2=\mathbb F_2$.
Since $\mathbb F_2$ is perfect, by \cite[Corollary 3.3.2(c)]{FJ}, the extension
$F/\mathbb F_2$ is separable and therefore regular.
\end{proof}

\begin{theorem}\label{thm:a6}
The alternating group $A_6$ is \textnormal{GAR} over $K$.
\end{theorem}

\begin{proof}
By Lemma~\ref{lem:group}, $F/\mathbb F_2$ is regular.
Since $D,T$ form a transcendence basis of
$F/\mathbb F_2$ and are algebraically independent
over $K$, the fields $F$ and $K$ are algebraically
independent over $\mathbb F_2$. Hence, they are
linearly disjoint over $\mathbb F_2$, and $FK/K$ is regular.
By \cite[Lemma~3.1.3]{FJ}, $F$ and $K(D,T)$
are linearly disjoint over $E$.
Hence, by \cite[Corollary~3.1.2]{FJ},
 $[FK:K(D,T)]=[F:E]$.
Hence, restriction induces
an isomorphism
$\Gal(FK/K(D,T))\cong\Gal(F/E)$. By Lemma~\ref{lem:group}, $\Gal(F/E)\cong\Aut(A_6)$.
By Lemma~\ref{lem:group}, we have
$F^{\Inn(A_6)}=\mathbb F_2(D,w)$. Hence,
$K(D,w)\subseteq(FK)^{\Inn(A_6)}$.
By Lemma~\ref{lem:quadratic}, we have
 $[K(D,w):K(D,T)]=4$.
Since $[\Aut(A_6):\Inn(A_6)]=4$, we obtain
 $(FK)^{\Inn(A_6)}=K(D,w)$.
Thus, condition~\textnormal{(a)} of
Definition~\ref{d1} is satisfied.

Let $E'$ be an extension of
$(FK)^{\Aut(A_6)}=K(D,T)$ such that
$E'\Ksep=\Ksep(D,w)$, and set $K'=E'\cap\Ksep$.
Since $\Ksep(D,w)=E'\Ksep$, the extension
$\Ksep(D,w)/E'$ is Galois. Set
$\Gamma=\Gal(\Ksep(D,w)/E')$.
By \cite[(1.6e)]{FJ}, via restriction,
\[
\Gamma
 \cong\Gal(\Ksep/K')
 \cong\Gal(\Ksep(D)/K'(D)).
\]
Since every $\sigma\in\Gamma$ fixes $D,T$, we have
$\sigma(r)-r,\sigma(y)-y\in\mathbb F_2$. Since $w=y+(D+1)r$, we have
\[
 \sigma(w)-w
 =\sigma(y)-y+(D+1)(\sigma(r)-r)
 \in\mathbb F_2(D)\subseteq\Ksep(D).
\]
The map $c:\Gamma\to\Ksep(D)$ given by
$c(\sigma)=\sigma(w)-w$ is continuous and, for every $\sigma,\tau\in\Gamma$,
\[
c(\sigma\tau)=c(\sigma)+\sigma(c(\tau)).
\]
By additive Hilbert~90 (e.g., \cite[Proposition~1.3.15(i)]{Poonen}),
there exists $b\in\Ksep(D)$ such that
$\sigma(w)-w=\sigma(b)-b$, for every $\sigma\in\Gamma$.
Set $w_0=w-b$. Then $\Gamma$ fixes $D,w_0$, and
\[
 \Ksep(D,w)=\Ksep(D,w_0).
\]
Since $b\in\Ksep(D)$ and $D,w$ are algebraically
independent over $\Ksep$, so are $D,w_0$.
Taking fixed fields, we obtain
\[
 E'=\Ksep(D,w_0)^\Gamma
   =K'(D,w_0).
\]
Thus, $E'$ is purely transcendental over
$K'=E'\cap\Ksep$, verifying condition~\textnormal{(b)}
of Definition~\ref{d1}.
\end{proof}

\section*{Appendix}

The following Python code verifies \eqref{edis}.
\begin{verbatim}
from sympy import Poly, discriminant, symbols
X, D, v = symbols("X D v")
g = X**10 + (D+1)*X**6 + D*X**4 + v*X**2 + D*X + 1+D**2
rhs = D**10 + 4*(D**11 + D**10*v + D**8*v)
assert all(c % 8 == 0 for c in Poly(discriminant(g,X)-rhs,D,v).coeffs())
\end{verbatim}

\noindent The following Python code verifies Table~\ref{tab:factor-degrees}
\begin{verbatim}
from sympy import symbols, Poly
from sympy.polys.agca.extensions import FiniteExtension

a, X = symbols("a X")
k = FiniteExtension(Poly(a**3 + a + 1, a, modulus=2))
x = Poly(X, X, domain=k)

def gcd_degree(p, q):
    while not q.is_zero:
        q = q.mul_ground(k.convert(q.LC())**(-1))
        p, q = q, p.rem(q)
    return p.degree()

for t in (0, 1):
    f = Poly(X**10 + (a+1)*X**6 + a*X**4
             + a**2*t*X**2 + a*X + 1+a**2, X, domain=k)
    h = x
    degrees = []
    for j in range(1, 9):
        h = (h**8).rem(f)
        degrees.append(gcd_degree(f, h-x))
    print(t, degrees)
\end{verbatim}

\section*{Declaration on the use of generative AI}
The author used ChatGPT-6.2 Astra (OpenAI) to explore proof strategies, check
intermediate arguments, identify relevant references, and draft and
revise portions of the manuscript. The author takes full responsibility
for the mathematical results, proofs, and citations.

\end{document}